\documentclass[12pt, a4paper]{amsart} 
\usepackage{amssymb,amsfonts,amsmath, psfrag,eepic,colordvi,graphicx,epsfig,ytableau, booktabs}
\usepackage{amssymb,latexsym, graphics, array}
\usepackage{MnSymbol}
\usepackage[enableskew]{youngtab}
\usepackage{float, enumerate,enumitem}
\usepackage{tikz,ifthen}
\usepackage{pgfplots}
\usetikzlibrary{math}
\topskip  
\numberwithin{equation}{section}
\newtheorem{theorem}{Theorem}[section]
\newtheorem{proposition}[theorem]{Proposition}
\newtheorem{corollary}[theorem]{Corollary}

\newtheorem{lemma}[theorem]{Lemma}

\usepackage{makecell} 
\usepackage[numbers,sort&compress]{natbib}
\usepackage{ytableau}
\usepackage{textcomp}
\usepackage{xcolor}
\usetikzlibrary{backgrounds}
\usetikzlibrary{positioning, matrix}
\usepackage{footnote}
\makesavenoteenv{enumerate}

\DeclareMathOperator{\ASM}{ASM}
\DeclareMathOperator{\HSASM}{HSASM}
\DeclareMathOperator{\sgn}{sgn}
\newcommand{\V}{\mathcal V}
\newcommand{\E}{\mathcal E}
\newcommand{\Odd}{\mathcal O}
\newcommand{\kk}{\mathbf k}
\newcommand{\xx}{\mathbf x}
\newcommand{\ww}{\mathbf w}
\newcommand{\MT}{\mathcal M}
\newcommand{\T}{\mathsf T}
\newcommand{\HH}{\mathcal H}
\title[Refined decomposition conjecture for alternating sign matrices]{Proof of a refined decomposition conjecture for alternating sign matrices}

\author[Lihong Yang]{Lihong Yang}
\address{Institute for Advanced Study in Mathematics,
Harbin Institute of Technology,
Heilongjiang 150001, P.R. China}
\email{lihong.yang.math@gmail.com}
\address{I.R.M.A., UMR 7501, Universit\'e de Strasbourg
et CNRS, 7 rue Ren\'e Descartes, F-67084 Strasbourg, France}
\email{lihong.yang@unistra.fr}

\date{December 20, 2026}

\begin{document}

\begin{abstract}
Mills, Robbins, and Rumsey conjectured a decomposition of the
$z$-enumeration of alternating sign matrices, where $z$ counts the
number of $-1$ entries. This conjecture was subsequently proved by
Kuperberg. In this paper, we prove a refinement of this decomposition
conjectured by Han and Yang, in which we also take into account the
position of the unique $1$ in the first row. By considering monotone
triangles with two different bottom rows, we obtain determinantal
formulas for both factors. We also obtain a decomposition for the
doubly refined enumeration when the two boundary parameters are equal.
\end{abstract}

\maketitle
\setlength{\abovedisplayskip}{9pt plus 2pt minus 4pt}
\setlength{\belowdisplayskip}{9pt plus 2pt minus 4pt}

\section{Introduction}\label{sec:intro}

An \emph{alternating sign matrix} (ASM) of order $n$ is an $n\times n$
matrix with entries in $\{0,1,-1\}$ such that the nonzero entries in
each row and each column alternate in sign, beginning and ending with $1$.
An ASM $A=(A_{i,j})$ of order $n$ is said to be \emph{horizontally symmetric}
if $A_{i,j}=A_{n+1-i,j}$ for $1\leq i,j\leq n$.
For example, the following matrix
\begin{equation}\label{m:asm}
 A=\left(
 \begin{array}{rrrrr}
 0&0&1&0&0\\
 0&1&-1&1&0\\
 1&-1&1&-1&1\\
 0&1&-1&1&0\\
 0&0&1&0&0
 \end{array}\right)
\end{equation}
is a horizontally symmetric ASM of order $5$.

Let $\ASM(n)$ and $\HSASM(n)$ denote the sets of all ASMs and all
horizontally symmetric ASMs of order $n$, respectively.
For an ASM $A$, let $\mu(A)$ be the number of $-1$ entries in $A$
and let $f(A)$ be the column index of the unique $1$ in the first
row of $A$. We have $\mu(A)=4$ and $f(A)=3$ for the matrix in
\eqref{m:asm}. Define
\begin{equation}\label{eq:A}
 A_n(z,\rho)=\sum_{A\in\ASM(n)}z^{\mu(A)}\rho^{f(A)}.
\end{equation}

Mills, Robbins, and Rumsey~\cite{MRR2} introduced ASMs in their
study of Dodgson's condensation method. Their investigation of
descending plane partitions also led to a proof of Macdonald's
conjecture on cyclically symmetric plane partitions~\cite{MRR1}.
Robbins and Rumsey~\cite{RR} subsequently obtained expansions
of determinants as sums over ASMs.

Two classical enumeration problems arise from \eqref{eq:A}.
Setting $z=\rho=1$, we obtain the number of ASMs of order $n$.
Mills, Robbins, and Rumsey~\cite{MRR2} conjectured that
\[
 A_n(1,1)=\prod_{j=1}^{n}\frac{(3j-2)!}{(n+j-1)!}.
\]
Zeilberger~\cite{Ze96a} gave the first proof of this conjecture.
Kuperberg~\cite{Ku96} gave another proof using the correspondence
between ASMs and square ice~\cite{EKLP} and the Izergin--Korepin
determinant~\cite{Iz87,KBI93}. Fischer and Konvalinka~\cite{FK20b,FK22}
later gave a bijective proof.

Setting only $z=1$, we obtain the refined enumeration of ASMs.
Zeilberger~\cite{Ze96b} proved the formula conjectured by Mills,
Robbins, and Rumsey~\cite{MRR2} for the coefficient of $\rho^r$
in $A_n(1,\rho)$. Fischer~\cite{Fi07} gave a proof using monotone
triangles, and Fischer and Konvalinka~\cite{FK20a} gave a bijective
proof. In this paper, we retain both parameters $z$ and $\rho$
and study the decomposition of $A_n(z,\rho)$.

Since the sum of the entries in each column is $1$, a horizontally
symmetric ASM must be of odd order. Moreover, each entry in the middle
row is odd. It follows that the middle row of a horizontally symmetric
ASM of order $2m+1$ is of the form
\[
 (1,-1,1,-1,\ldots,1).
\]
Consequently, the number of $-1$ entries strictly above the middle
row is $(\mu(A)-m)/2$. As the first and last columns already contain
a $1$ in the middle row, we have $2\leq f(A)\leq 2m$ for $m\geq1$.
Following Han and Yang~\cite{HY}, we define
\begin{equation}\label{eq:Bodd}
 B_{2m+1}(z,\rho)=
 \sum_{A\in\HSASM(2m+1)}z^{\frac{\mu(A)-m}{2}}\rho^{f(A)-2}.
\end{equation}
For instance, the matrix in \eqref{m:asm} contributes $z^4\rho^3$
to $A_5(z,\rho)$ and $z\rho$ to $B_5(z,\rho)$.

Mills, Robbins, and Rumsey~\cite{MRR2} proposed a decomposition
conjecture concerning the $z$-enumeration of ASMs. Write
$A_n(z)=A_n(z,1)$ and $B_{2m+1}(z)=B_{2m+1}(z,1)$.
Kuperberg~\cite{Ku96,Ku02} proved that there exist polynomials
$B_{2m}(z)$ such that
\begin{align}
 A_{2m+1}(z)&=B_{2m+1}(z)B_{2m+2}(z),\label{eq:origodd}\\
 A_{2m}(z)&=2B_{2m}(z)B_{2m+1}(z).\label{eq:origeven}
\end{align}
In Kuperberg's notation, the odd factor is given by the
$z$-enumeration of vertically symmetric ASMs. Transposing the
matrices gives the interpretation in \eqref{eq:Bodd} with $\rho=1$.

It is natural to ask whether the above decomposition still holds
when the position of the $1$ in the first row is taken into account.
For example, we have
\[
 B_3(z,\rho)=1,\qquad B_5(z,\rho)=\rho^2+z\rho+1.
\]
On the other hand, by \eqref{eq:A}, we obtain
\begin{align*}
 A_2(z,\rho)&=\rho(\rho+1),\\
 A_3(z,\rho)&=\rho\big(2\rho^2+(z+2)\rho+2\big),\\
 A_4(z,\rho)&=\rho(\rho+1)(z+6)(\rho^2+z\rho+1).
\end{align*}
Notice that the factor $z+6$ in $A_4(z,\rho)$ is precisely the
polynomial $2\rho^2+(z+2)\rho+2$ in $A_3(z,\rho)/\rho$
evaluated at $\rho=1$.

The main purpose of this paper is to prove the following
conjecture of Han and Yang~\cite[Conjecture~7.2]{HY}.

\begin{theorem}\label{th:main}
There exists a family of polynomials
$(B_{2m}(z,\rho))_{m\geq1}$ in $\mathbb Z[z,\rho]$ with
$B_2(z,\rho)=1$ such that, for $m\geq1$,
\begin{align}
 A_{2m+1}(z,\rho)&=\rho B_{2m+1}(z,1)B_{2m+2}(z,\rho),
    \label{eq:odd}\\
 A_{2m}(z,\rho)&=\rho(\rho+1)B_{2m}(z,1)B_{2m+1}(z,\rho).
    \label{eq:even}
\end{align}
\end{theorem}

Setting $\rho=1$ in \eqref{eq:odd} and \eqref{eq:even}, we recover
\eqref{eq:origodd} and \eqref{eq:origeven}, respectively.
For $z=1$, the identity \eqref{eq:even} is equivalent to a result
of Razumov and Stroganov~\cite{RS} on the refined enumeration
of vertically symmetric ASMs. Indeed, by \eqref{eq:origodd},
we may rewrite \eqref{eq:even} for $m\geq2$ as
\begin{equation}\label{eq:RS}
 \frac{\rho B_{2m+1}(z,\rho)}{B_{2m-1}(z,1)}
 =\frac{\rho}{\rho+1}\,
 \frac{A_{2m}(z,\rho)}{\rho A_{2m-1}(z,1)}.
\end{equation}
After transposition, the exponent $f(A)-1$ on the left-hand side
records the number of entries above the unique $1$ in the first
column. Thus \eqref{eq:RS} reduces to the generating function
identity of Razumov and Stroganov at $z=1$.

In Section~\ref{sec:mt}, we relate $A_n(z,\rho)$ and $B_{2m+1}(z,\rho)$
to monotone triangles with bottom rows $(1,2,\ldots,n)$ and
$(1,3,\ldots,2m-1)$, respectively. Using a formula of Fischer and
Schreier-Aigner, we derive two determinantal formulas in
Section~\ref{sec:det}. The key observation is that, after a change
of columns in the first determinant, replacing a variable by its
reciprocal changes the signs of the entries in the even-numbered
columns of the corresponding row and leaves the other entries
unchanged. In Section~\ref{sec:proof}, we use this property to
factor the determinant and prove Theorem~\ref{th:main}.
In Section~\ref{sec:double}, we consider the doubly refined
enumeration when the two boundary parameters are equal.
Finally, in Section~\ref{sec:conseq}, we study some properties
of the polynomials $B_n(z,\rho)$.

\section{Monotone triangles}\label{sec:mt}

A \emph{monotone triangle} of order $n$ is a triangular array
$M=(m_{i,j})_{1\leq j\leq i\leq n}$ of integers, where the entries
in each row are strictly increasing and
\[
 m_{i+1,j}\leq m_{i,j}\leq m_{i+1,j+1}
 \quad (1\leq j\leq i<n).
\]
An entry $m_{i,j}$ with $i<n$ is said to be \emph{special} if
$m_{i+1,j}<m_{i,j}<m_{i+1,j+1}$. Let $s(M)$ denote the number of
special entries in $M$.

Recall that an ASM $A$ of order $n$ corresponds to a monotone
triangle with bottom row $(1,2,\ldots,n)$. For $1\leq i\leq n$,
the $i$th row of the triangle consists of the column indices $j$
for which $\sum_{k=1}^i A_{k,j}=1$, arranged in increasing order.
For example, the ASM in \eqref{m:asm} corresponds to the following
monotone triangle, where the special entries are in boldface.
\begin{equation}\label{m:triangle}
\begin{array}{*{9}{c}}
 &&&&\mathbf{3}\\
 &&&\mathbf{2}&&\mathbf{4}\\
 &&1&&\mathbf{3}&&5\\
 &1&&2&&4&&5\\
 1&&2&&3&&4&&5
\end{array}
\end{equation}
Conversely, we obtain the $i$th row of $A$ by subtracting the
indicator vector of the $(i-1)$st row of the triangle from that of
the $i$th row, where the zeroth row is empty. The interlacing
condition implies that each partial sum of the resulting row is
either $0$ or $1$. A $-1$ occurs precisely when an entry of the
$(i-1)$st row does not appear in the $i$th row. Hence
\[
 \mu(A)=s(M),\qquad f(A)=m_{1,1}.
\]

Under this correspondence, prescribing the first two rows of an
ASM is equivalent to prescribing the first two rows of its
monotone triangle. Fischer and Romik~\cite{FR09} studied this
refinement, and Karklinsky and Romik~\cite{KR10} obtained an
explicit formula for it. Fischer~\cite{Fi11} considered monotone
trapezoids with prescribed top and bottom rows. Here we fix the
bottom row of a monotone triangle and keep track of its top entry
and the number of special entries.

Let $\MT(\kk)$ denote the set of monotone triangles with bottom
row $\kk=(k_1,\ldots,k_n)$, where $1\leq k_1<\cdots<k_n$. Define
\[
 T_{\kk}(z,\rho)=
 \sum_{M\in\MT(\kk)}z^{s(M)}\rho^{m_{1,1}-1}.
\]
The following lemma gives the two specializations needed in the sequel.

\begin{lemma}\label{lem:mt}
For $n,m\geq1$, we have
\begin{align}
 A_n(z,\rho)&=\rho\,T_{(1,2,\ldots,n)}(z,\rho),\label{eq:mtA}\\
 B_{2m+1}(z,\rho)&=T_{(1,3,\ldots,2m-1)}(z,\rho).\label{eq:mtB}
\end{align}
\end{lemma}

\begin{proof}
The first identity follows immediately from the above correspondence.
To prove \eqref{eq:mtB}, let $A\in\HSASM(2m+1)$. By horizontal
symmetry, we have
\[
 \sum_{i=1}^{m} A_{i,j}=\frac{1-A_{m+1,j}}{2}
 =\begin{cases}
 0,&\text{if $j$ is odd},\\
 1,&\text{if $j$ is even}.
 \end{cases}
\]
Thus the first $m$ rows of the corresponding monotone triangle
form a monotone triangle with bottom row $(2,4,\ldots,2m)$.

Conversely, such a triangle determines the first $m$ rows of $A$.
We insert the row $(1,-1,\ldots,-1,1)$ and then append the first
$m$ rows in reverse order. To see that the resulting matrix is an
ASM, let $C_i$ be the vector of column sums of its first $i$ rows,
with $C_0=\mathbf 0$. We have $C_{m+1}=\mathbf 1-C_m$ and, more
generally,
\[
 C_{m+1+i}=\mathbf 1-C_{m-i}\quad (0\leq i\leq m).
\]
It follows that each column partial sum is either $0$ or $1$ and
that $C_{2m+1}=\mathbf 1$.

Subtracting $1$ from each entry of the triangle of order $m$ gives
a monotone triangle with bottom row $(1,3,\ldots,2m-1)$ and top
entry $f(A)-1$. Its special entries correspond to the $-1$ entries
of $A$ strictly above the middle row. This proves \eqref{eq:mtB}.
\end{proof}

For instance, taking the first two rows of \eqref{m:triangle} and
subtracting $1$ from each entry gives the second of the three triangles
\[
 \begin{array}{ccc}&1&\\1&&3\end{array}
 \qquad
 \begin{array}{ccc}&\mathbf{2}&\\1&&3\end{array}
 \qquad
 \begin{array}{ccc}&3&\\1&&3\end{array}.
\]
Their respective weights are $1$, $z\rho$ and $\rho^2$, which
gives $B_5(z,\rho)=1+z\rho+\rho^2$.

We now recall a multivariate generating function for monotone
triangles due to Fischer and Schreier-Aigner~\cite{FSA23}.
Let $\xx=(x_1,\ldots,x_n)$ and set
\[
 t=z-2,\qquad \Phi(x,y)=1+tx+xy.
\]
Define
\begin{equation}\label{eq:sym}
 F_{\kk}(\xx)=\sum_{\pi\in\mathfrak S_n}
 \prod_{i=1}^n x_{\pi(i)}^{k_i-1}
 \prod_{1\leq i<j\leq n}
 \frac{\Phi(x_{\pi(i)},x_{\pi(j)})}{x_{\pi(j)}-x_{\pi(i)}}.
\end{equation}
Throughout this paper, we write
$\V(\xx)=\prod_{1\leq i<j\leq n}(x_j-x_i)$.
Since $\V(\xx)F_{\kk}(\xx)$ is an alternating polynomial,
$F_{\kk}(\xx)$ is a symmetric polynomial in $x_1,\ldots,x_n$
with coefficients in $\mathbb Z[z]$. In particular, we may
specialize several variables to the same value after division.
We use $a^k$ in a list of arguments to denote $k$ copies of $a$.

\begin{lemma}\label{lem:sym}
For each strictly increasing sequence $\kk$ of positive integers,
we have
\begin{equation}\label{eq:special}
 F_{\kk}(\rho,1^{n-1})=T_{\kk}(z,\rho).
\end{equation}
\end{lemma}

\begin{proof}
We apply the operator formula of Fischer and Schreier-Aigner
\cite[Theorem~3.1]{FSA23} with $u=v=1$ and $w=t$ in their
notation. We give the details of the specialization.

For a monotone triangle $M$ and $1\leq i<n$, let $l_i$, $r_i$ and $s_i$ be the
numbers of entries in row $i$ which are equal to their lower left
neighbors, equal to their lower right neighbors, and special,
respectively. Let $\sigma_i$ be the sum of the entries in row $i$.
Put $\sigma_0=l_0=r_0=s_0=0$ and
$d_i=\sigma_i-\sigma_{i-1}+r_{i-1}-l_{i-1}$.
Let $\T_i$ be the shift operator which replaces $k_i$ by $k_i+1$.
Writing the Schur function indexed by $(k_n,\ldots,k_1)$
as a quotient of alternants~\cite[Chapter~I, Section~3]{Macdonald1995},
we obtain
\begin{equation}\label{eq:shift}
\begin{aligned}
 &\sum_{M\in\MT(\kk)}\prod_{i=1}^n
 x_i^{d_i}(t+x_i+x_i^{-1})^{s_{i-1}}\\
 &\quad =
 \prod_{1\leq i<j\leq n}
 (\T_i+\T_j^{-1}+t\T_i\T_j^{-1})
 \frac{\det\big[x_i^{k_j+j-1}\big]_{1\leq i,j\leq n}}{\V(\xx)}.
\end{aligned}
\end{equation}
In the expansion of the determinant, the operator indexed by
$(i,j)$ multiplies the term corresponding to $\pi$ by
\[
 x_{\pi(i)}+x_{\pi(j)}^{-1}
      +t x_{\pi(i)}x_{\pi(j)}^{-1}
 =\frac{\Phi(x_{\pi(i)},x_{\pi(j)})}{x_{\pi(j)}}.
\]
For each $j$, the denominator $x_{\pi(j)}$ occurs $j-1$ times.
Consequently, the right-hand side of \eqref{eq:shift} is
$x_1\cdots x_n F_{\kk}(\xx)$.

Dividing both sides of \eqref{eq:shift} by $x_1\cdots x_n$ and
setting $x_1=\rho$ and $x_2=\cdots=x_n=1$, we obtain
\[
 F_{\kk}(\rho,1^{n-1})=
 \sum_{M\in\MT(\kk)}\rho^{m_{1,1}-1}(t+2)^{s(M)}
 =T_{\kk}(z,\rho),
\]
since $d_1=m_{1,1}$ and $s_0=0$.
\end{proof}

For simplicity, write
\[
 F_n(\xx)=F_{(1,2,\ldots,n)}(\xx),\qquad
 G_m(\xx)=F_{(1,3,\ldots,2m-1)}(\xx),
\]
where $\xx$ consists of $n$ and $m$ variables, respectively.
Combining Lemmas~\ref{lem:mt} and~\ref{lem:sym}, we obtain
\begin{equation}\label{eq:dictionary}
 A_n(z,\rho)=\rho F_n(\rho,1^{n-1}),\qquad
 B_{2m+1}(z,\rho)=G_m(\rho,1^{m-1}).
\end{equation}

\section{Two determinantal formulas}\label{sec:det}

Aigner~\cite{Ai21} obtained a binomial determinant for
$A_n(2+q+q^{-1},1)$. For the doubly refined enumeration, Han
and Yang~\cite{HY} used a formula of Lascoux~\cite{La99} for
square ice. In view of \eqref{eq:dictionary}, we seek determinantal
formulas for $F_n(\xx)$ and $G_m(\xx)$ that allow us to compare
their columns.

For $j\geq0$, let
\[
 h_j(a,b)=\sum_{k=0}^j a^{j-k}b^k.
\]
For a polynomial $g(s)$, write
$[a,b]g=(g(a)-g(b))/(a-b)$. In particular,
$[a,b]s^{j+1}=h_j(a,b)$.

We shall use the following form of the antisymmetrization identity
of Fischer and Schreier-Aigner~\cite[Lemma~4.1]{FSA24}.
It is obtained by cancelling $\prod_{i=1}^n(U_i-V_i)$ on both sides
of their identity. For completeness, we include a short proof.

\begin{lemma}\label{lem:alternant}
Let $U_1,\ldots,U_n$ and $V_1,\ldots,V_n$ be indeterminates. Then
\begin{equation}\label{eq:divdiff}
 \sum_{\pi\in\mathfrak S_n}\sgn(\pi)
 \prod_{1\leq i<j\leq n}(U_{\pi(j)}-V_{\pi(i)})
 =\det\big[h_{j-1}(U_i,V_i)\big]_{1\leq i,j\leq n}.
\end{equation}
\end{lemma}

\begin{proof}
We proceed by induction on $n$. The identity is clear for $n=1$.
For $n\geq2$, let $g(s)=\prod_{k=1}^n(s-V_k)$. Since $g(s)$ is
monic of degree $n$ and the divided difference of a constant is zero,
we may replace the last column of the determinant in \eqref{eq:divdiff}
by the column with $i$th entry
\[
 [U_i,V_i]g=\prod_{k\ne i}(U_i-V_k).
\]
Expanding the resulting determinant along its last column and
applying the induction hypothesis, we see that the term corresponding
to row $i$ is the sum of all the terms on the left-hand side of
\eqref{eq:divdiff} with $\pi(n)=i$. Indeed, moving $i$ to the last
position contributes the sign $(-1)^{n-i}=(-1)^{n+i}$. This
completes the proof.
\end{proof}

Let
\begin{equation}\label{eq:variables}
 u(x)=x,\quad v(x)=-t-x^{-1},\quad
 p(s)=s(s+t),\quad w(x)=x+x^{-1}-2.
\end{equation}
We write $u_i=u(x_i)$, $v_i=v(x_i)$, $w_i=w(x_i)$ and
$\ww=(w_1,\ldots,w_n)$ when $\xx$ has length $n$. Furthermore, let
\[
 a_i=p(u_i)=x_i^2+tx_i,\qquad
 b_i=p(v_i)=x_i^{-2}+tx_i^{-1}.
\]
The following proposition explains the choice of the polynomial $p(s)$.

\begin{proposition}\label{prop:FG}
We have
\begin{align}
 F_n(\xx)&=(x_1\cdots x_n)^{n-1}
 \frac{\det\big[h_{j-1}(u_i,v_i)\big]_{1\leq i,j\leq n}}{\V(\xx)},
 \label{eq:Fdet}\\
 G_m(\xx)&=(x_1\cdots x_m)^{m-1}
 \frac{\det\big[h_{j-1}(a_i,b_i)\big]_{1\leq i,j\leq m}}{\V(\ww)}.
 \label{eq:Gdet}
\end{align}
\end{proposition}

\begin{proof}
When $k_i=1+d(i-1)$, the first product in \eqref{eq:sym} is
$\prod_{i<j}x_{\pi(j)}^d$. Thus, to obtain the two determinants,
we need to consider $y^d\Phi(x,y)/(y-x)$ for $d=1,2$.

For $d=1$, we have
\begin{equation}\label{eq:step1}
 y\,\frac{\Phi(x,y)}{y-x}=xy\,\frac{u(y)-v(x)}{y-x}.
\end{equation}
Substituting \eqref{eq:step1} into \eqref{eq:sym} gives
\[
 F_n(\xx)=\frac{(x_1\cdots x_n)^{n-1}}{\V(\xx)}
 \sum_{\pi\in\mathfrak S_n}\sgn(\pi)
 \prod_{1\leq i<j\leq n}(u_{\pi(j)}-v_{\pi(i)}).
\]
By Lemma~\ref{lem:alternant}, we obtain \eqref{eq:Fdet}.

For $d=2$, we observe that
\begin{align*}
 p(u(y))-p(v(x))&=(y-x^{-1})(y+t+x^{-1}),\\
 w(y)-w(x)&=(y-x)(1-x^{-1}y^{-1}).
\end{align*}
It follows that
\begin{equation}\label{eq:step2}
 y^2\,\frac{\Phi(x,y)}{y-x}
 =xy\,\frac{p(u(y))-p(v(x))}{w(y)-w(x)}.
\end{equation}
Using \eqref{eq:step2} instead of \eqref{eq:step1} and applying
Lemma~\ref{lem:alternant} with $U_i=a_i$ and $V_i=b_i$, we obtain
\eqref{eq:Gdet}.
\end{proof}

Notice that replacing $x_i$ by $x_i^{-1}$ interchanges $a_i$ and $b_i$.
In particular, $h_j(a_i,b_i)$ is invariant under this replacement.
As $t=z-2$, a direct computation gives
\begin{equation}\label{eq:SP}
\begin{aligned}
 a_i+b_i&=S(w_i), & S(w)&=w^2+(z+2)w+2z-2,\\
 a_ib_i&=P(w_i), & P(w)&=(z-1)^2+(z-2)w.
\end{aligned}
\end{equation}
Define $O_{-1}(w)=0$, $O_0(w)=E_0(w)=1$ and, for $j\geq1$,
\begin{align}
 O_j(w)&=S(w)O_{j-1}(w)-P(w)O_{j-2}(w),\label{eq:O}\\
 E_j(w)&=2O_j(w)+\big(w(w+4)-S(w)\big)O_{j-1}(w).\label{eq:E}
\end{align}
Since $h_j(a,b)=(a+b)h_{j-1}(a,b)-ab\,h_{j-2}(a,b)$ for $j\geq2$,
we have
\begin{equation}\label{eq:hj}
 h_j(a_i,b_i)=O_j(w_i).
\end{equation}
The polynomials $E_j(w)$ will arise in the proof of
Lemma~\ref{lem:columns}.

For $\ww = (w_1,\ldots,w_m)$, define
\begin{equation}\label{eq:EO}
\begin{aligned}
 \E_m(\ww)&=\frac{\det\big[E_{j-1}(w_i)\big]_{1\leq i,j\leq m}}
                    {\V(\ww)},\\
 \Odd_m(\ww)&=\frac{\det\big[O_{j-1}(w_i)\big]_{1\leq i,j\leq m}}
                    {\V(\ww)}.
\end{aligned}
\end{equation}
We adopt the convention that $\E_0=\Odd_0=\V(\varnothing)=1$.
Both determinants in \eqref{eq:EO} are alternating polynomials in
$w_1,\ldots,w_m$. Thus the quotients are symmetric polynomials
over $\mathbb Z[z]$. Since the degrees of $E_j(w)$ and $O_j(w)$
in $w$ are at most $2j$, the degree of each quotient in any one
variable is at most $2(m-1)-(m-1)=m-1$.

By \eqref{eq:Gdet} and \eqref{eq:hj}, we have
\begin{equation}\label{eq:Gfinal}
 G_m(\xx)=(x_1\cdots x_m)^{m-1}\Odd_m(w_1,\ldots,w_m).
\end{equation}
Setting $\xx=(\rho,1^{m-1})$ in \eqref{eq:Gfinal} and using
\eqref{eq:dictionary}, we obtain a determinantal formula for the
odd factor. We define the even factor by replacing $\Odd_m$ by $\E_m$.
More precisely, we have
\begin{align}
 B_{2m+1}(z,\rho)&=\rho^{m-1}\Odd_m(0^{m-1},w(\rho)),\label{eq:explicitodd}\\
 B_{2m}(z,\rho)&:=\rho^{m-1}\E_m(0^{m-1},w(\rho)).\label{eq:expliciteven}
\end{align}
In particular, $B_2(z,\rho)=1$. Since $w(\rho)=(\rho-1)^2/\rho$,
the degree bound obtained above implies that \eqref{eq:expliciteven}
defines a polynomial in $\mathbb Z[z,\rho]$.

For example, we have $O_1(w)=S(w)$ and $E_1(w)=S(w)+w(w+4)$.
It follows from \eqref{eq:EO} that
\[
 \Odd_2(0,w)=w+z+2,\qquad \E_2(0,w)=2w+z+6.
\]
Consequently,
\[
 B_5(z,\rho)=\rho^2+z\rho+1,\qquad
 B_4(z,\rho)=2\rho^2+(z+2)\rho+2,
\]
in agreement with the examples given in Section~\ref{sec:intro}.

\section{Proof of Theorem~\ref{th:main}}\label{sec:proof}

We now show that the polynomials defined by \eqref{eq:expliciteven}
satisfy \eqref{eq:odd} and \eqref{eq:even}. The use of pairs of
reciprocal variables in the proof is motivated by Kuperberg's
proof of the decomposition of $A_n(z)$~\cite{Ku96,Ku02}.
Here we keep one variable $\rho$ free in order to retain the
position of the $1$ in the first row.

We first perform a sequence of column operations on the determinant
in \eqref{eq:Fdet}. Let $d(x)=x-x^{-1}$ and $w=w(x)$. Denote by
$R_n(x)$ the row vector consisting of the first $n$ entries of
\[
 \big(E_0(w),d(x)O_0(w),E_1(w),d(x)O_1(w),E_2(w),\ldots\big).
\]
Let $D_n(\xx)$ be the determinant whose $i$th row is $R_n(x_i)$.

\begin{lemma}\label{lem:columns}
For $n\geq1$, we have
\begin{equation}\label{eq:columns}
 D_n(\xx)=2^{\lfloor(n-1)/2\rfloor}
 \det\big[h_{j-1}(u_i,v_i)\big]_{1\leq i,j\leq n}.
\end{equation}
\end{lemma}

\begin{proof}
Recall that the $(i,j)$ entry of the determinant on the right-hand
side of \eqref{eq:columns} is $[u_i,v_i]s^j$.
We replace $s,s^2,\ldots,s^n$ by $g_1(s),g_2(s),\ldots,g_n(s)$,
where $g_1(s)=s$ and, for $k\geq1$,
\[
 g_{2k}(s)=p(s)^k,\qquad
 g_{2k+1}(s)=(2s+t)p(s)^k.
\]
Since $g_j(s)$ is of degree $j$ with leading coefficient $2$ for
odd $j\geq3$ and $1$ otherwise, this change of columns multiplies
the determinant by $2^{\lfloor(n-1)/2\rfloor}$.

It remains to show that the $i$th row of the resulting determinant
is $R_n(x_i)$. For simplicity, write $u=u_i$, $v=v_i$, $a=a_i$,
$b=b_i$, $w=w_i$ and $d=d(x_i)$. By \eqref{eq:variables}, we have
\[
 u+v+t=d,\qquad a-b=(u-v)d,\qquad d^2=w(w+4).
\]
Clearly, $[u,v]g_1=1$. For $k\geq1$, by \eqref{eq:hj}, we obtain
\begin{equation}\label{eq:evencol}
 [u,v]g_{2k}=\frac{a^k-b^k}{u-v}
 =d\,h_{k-1}(a,b)=d\,O_{k-1}(w).
\end{equation}
On the other hand, since $2u+t=d+(u-v)$ and $2v+t=d-(u-v)$,
we have
\begin{align*}
 [u,v]g_{2k+1}
 &=\frac{(2u+t)a^k-(2v+t)b^k}{u-v}\\
 &=a^k+b^k+d^2 h_{k-1}(a,b)\\
 &=2h_k(a,b)+\big(d^2-a-b\big)h_{k-1}(a,b)\\
 &=2O_k(w)+\big(w(w+4)-S(w)\big)O_{k-1}(w)\\
 &=E_k(w).
\end{align*}
This completes the proof of the lemma.
\end{proof}

Since $w(x^{-1})=w(x)$ and $d(x^{-1})=-d(x)$, the rows
$R_n(x)$ and $R_n(x^{-1})$ agree in the odd-numbered columns and
have opposite entries in the even-numbered columns. We shall use
this observation to establish the following two identities.

\begin{proposition}\label{prop:pair}
For $s\geq0$, let
\[
 Y_s=(y_1,y_1^{-1},\ldots,y_s,y_s^{-1}),\qquad
 W_s=(w(y_1),\ldots,w(y_s)).
\]
Then
\begin{align}
 F_{2s+1}(Y_s,\rho)
 &=\rho^s\Odd_s(W_s)\E_{s+1}(W_s,w(\rho)),\label{eq:pairodd}\\
 F_{2s+2}(Y_s,1,\rho)
 &=(\rho+1)\rho^s\E_{s+1}(W_s,0)
             \Odd_{s+1}(W_s,w(\rho)).\label{eq:paireven}
\end{align}
\end{proposition}

\begin{proof}
We first consider the numerator in \eqref{eq:Fdet}. By
Lemma~\ref{lem:columns}, it suffices to evaluate $D_n$ with
$n=2s+1$ or $2s+2$. For $1\leq i\leq s$, replace rows $2i-1$
and $2i$ simultaneously by
\begin{equation}\label{eq:rows}
 \frac{R_n(y_i)+R_n(y_i^{-1})}{2}
 \quad\text{and}\quad
 R_n(y_i^{-1})-R_n(y_i),
\end{equation}
respectively. This operation leaves the determinant unchanged.
The first row in \eqref{eq:rows} has zeros in the even-numbered
columns. The second row has zeros in the odd-numbered columns,
and its entry in column $2j$ is
\[
 2(y_i^{-1}-y_i)O_{j-1}(w(y_i)).
\]
Moving the odd-numbered rows before the even-numbered rows,
without changing their relative orders, and applying the same
permutation to the columns, we obtain a block triangular matrix. The two permutations contribute
the same sign, so their product is $1$.

For example, when $n=4$, let $w_1=w(y_1)$, $w_*=w(\rho)$
and $c_1=y_1^{-1}-y_1$. Since $d(1)=0$, we have
\[
 D_4(y_1,y_1^{-1},1,\rho)=2c_1
 \begin{vmatrix}
  1&E_1(w_1)&0&0\\
  1&E_1(0)&0&0\\
  0&0&1&O_1(w_1)\\
  1&E_1(w_*)&d(\rho)&d(\rho)O_1(w_*)
 \end{vmatrix}.
\]
In this case, only the lower right block contributes a factor
depending on $\rho$.

In general, put $C_s=\prod_{i=1}^s(y_i^{-1}-y_i)$ and
$w_*=w(\rho)$. For $n=2s+1$, the last row $R_n(\rho)$ is moved
to row $s+1$. The lower left block is zero. By \eqref{eq:EO},
we obtain
\begin{equation}\label{eq:Dodd}
\begin{aligned}
 D_{2s+1}(Y_s,\rho)
 &=2^s C_s\V(W_s,w_*)\V(W_s)\\
 &\quad{}\times\E_{s+1}(W_s,w_*)\Odd_s(W_s).
\end{aligned}
\end{equation}
For $n=2s+2$, the row $R_n(1)$ is moved to row $s+1$, while
$R_n(\rho)$ remains the last row. As $d(1)=0$, the upper right
block is zero. Taking the factor $d(\rho)$ out of the last row
of the lower right block, we obtain
\begin{equation}\label{eq:Deven}
\begin{aligned}
 D_{2s+2}(Y_s,1,\rho)
 &=2^s C_s d(\rho)\V(W_s,0)\V(W_s,w_*)\\
 &\quad{}\times\E_{s+1}(W_s,0)\Odd_{s+1}(W_s,w_*).
\end{aligned}
\end{equation}

We next consider the denominator in \eqref{eq:Fdet}. Since
\[
 (x-y_i)(x-y_i^{-1})=x\big(w(x)-w(y_i)\big),
\]
the four factors corresponding to the pairs $(y_i,y_i^{-1})$ and
$(y_j,y_j^{-1})$ with $i<j$ have product
$\big(w(y_j)-w(y_i)\big)^2$. Thus
$\V(Y_s)=C_s\V(W_s)^2$. Applying the above identity again with
$x=\rho$ and $x=1$ gives
\begin{align}
 \V(Y_s,\rho)&=C_s\rho^s\V(W_s)\V(W_s,w_*),\label{eq:Vodd}\\
 \V(Y_s,1,\rho)&=C_s\rho^s(\rho-1)\V(W_s,0)\V(W_s,w_*).
 \label{eq:Veven}
\end{align}
By \eqref{eq:Fdet} and \eqref{eq:columns}, we have
\begin{align*}
 F_{2s+1}(Y_s,\rho)
 &=\frac{\rho^{2s}D_{2s+1}(Y_s,\rho)}{2^s\V(Y_s,\rho)},\\
 F_{2s+2}(Y_s,1,\rho)
 &=\frac{\rho^{2s+1}D_{2s+2}(Y_s,1,\rho)}{2^s\V(Y_s,1,\rho)}.
\end{align*}
Substituting \eqref{eq:Dodd}--\eqref{eq:Veven} into the above
identities and using
\[
 \frac{\rho\,d(\rho)}{\rho-1}=\rho+1,
\]
we obtain \eqref{eq:pairodd} and \eqref{eq:paireven}.
\end{proof}

\begin{proof}[Proof of Theorem~\ref{th:main}]
Since the quotients in \eqref{eq:EO} are polynomials, we may now
set $y_1=\cdots=y_s=1$ in Proposition~\ref{prop:pair}. By symmetry
of $F_n$ and \eqref{eq:dictionary}, taking $s=m$ in
\eqref{eq:pairodd} gives
\begin{align*}
 A_{2m+1}(z,\rho)
 &=\rho F_{2m+1}(1^{2m},\rho)\\
 &=\rho\,\Odd_m(0^m)\,\rho^m\E_{m+1}(0^m,w(\rho))\\
 &=\rho B_{2m+1}(z,1)B_{2m+2}(z,\rho),
\end{align*}
where the last equality follows from \eqref{eq:explicitodd} and
\eqref{eq:expliciteven}. Similarly, taking $s=m-1$ in
\eqref{eq:paireven}, we obtain
\begin{align*}
 A_{2m}(z,\rho)
 &=\rho F_{2m}(1^{2m-1},\rho)\\
 &=\rho(\rho+1)\E_m(0^m)\,\rho^{m-1}\Odd_m(0^{m-1},w(\rho))\\
 &=\rho(\rho+1)B_{2m}(z,1)B_{2m+1}(z,\rho).
\end{align*}
This completes the proof of Theorem~\ref{th:main}.
\end{proof}

\section{A doubly refined enumeration}\label{sec:double}

Following Han and Yang~\cite{HY}, we denote the doubly refined
generating function for ASMs by
\begin{equation}\label{eq:double}
 A_n(z,\rho,\tau)=
 \sum_{A\in\ASM(n)}z^{\mu(A)}\rho^{f(A)}\tau^{\ell(A)},
\end{equation}
where $\ell(A)$ denotes the column index of the unique $1$ in the
last row of $A$. Clearly, $A_n(z,\rho,1)=A_n(z,\rho)$.

Mills, Robbins, and Rumsey~\cite{MRR3} considered the positions
of the $1$'s in the first and last rows in connection with totally
symmetric self-complementary plane partitions. For $z=1$,
Stroganov~\cite{St06} expressed the doubly refined enumeration
in terms of singly refined enumerations. Fonseca and
Zinn-Justin~\cite{FZ08} proved the corresponding equinumeration
with totally symmetric self-complementary plane partitions.
Ayyer and Romik~\cite{AR13} and Behrend~\cite{Beh13} also studied
refinements involving three and four sides of the matrix.

Behrend, Di Francesco, and Zinn-Justin~\cite{BEZ12,BEZ13} related
the singly and doubly refined enumerations of ASMs to those of
descending plane partitions, taking into account the inversion
number and the number of $-1$ entries. In their notation,
the two boundary statistics are $f(A)-1$ and $n-\ell(A)$.
Consequently, the specialization $\tau=\rho$ in \eqref{eq:double}
corresponds to a pair of reciprocal boundary variables in their
generating function. The following corollary shows that in this
case both factors in the decomposition retain the parameter $\rho$.

\begin{corollary}\label{cor:double}
For $m\geq1$, we have
\begin{align}
 A_{2m+1}(z,\rho,\rho)
 &=\rho^3 B_{2m+1}(z,\rho)B_{2m+2}(z,\rho),\label{eq:doubleodd}\\
 A_{2m}(z,\rho,\rho)
 &=2\rho^3 B_{2m}(z,\rho)B_{2m+1}(z,\rho).\label{eq:doubleeven}
\end{align}
\end{corollary}

\begin{proof}
Let $n\geq2$. For the monotone triangle corresponding to an
ASM $A$ of order $n$, the penultimate row is obtained from
$(1,2,\ldots,n)$ by deleting $\ell(A)$. In the notation of the
proof of Lemma~\ref{lem:sym}, we have
\[
 s_{n-1}=0,\quad l_{n-1}=\ell(A)-1,\quad
 r_{n-1}=n-\ell(A),\quad \sigma_n-\sigma_{n-1}=\ell(A).
\]
Thus $d_n-1=n-\ell(A)$. Taking $x_1=\rho$, $x_n=\tau^{-1}$ and
all other variables equal to $1$ in \eqref{eq:shift}, we obtain
\begin{equation}\label{eq:Fdouble}
 A_n(z,\rho,\tau)=\rho\tau^n F_n(\rho,1^{n-2},\tau^{-1}).
\end{equation}
In particular, when $\tau=\rho$, the two boundary variables
in $F_n$ form a reciprocal pair.

For $n=2m+1$, set $y_1=\rho$, $y_2=\cdots=y_m=1$ in $Y_m$
and take the last argument of $F_{2m+1}$ in \eqref{eq:pairodd}
to be $1$. By \eqref{eq:Fdouble} and the symmetry of $F_{2m+1}$,
we have
\begin{align*}
 A_{2m+1}(z,\rho,\rho)
 &=\rho^{2m+2}\Odd_m(0^{m-1},w(\rho))
                  \E_{m+1}(0^m,w(\rho))\\
 &=\rho^3 B_{2m+1}(z,\rho)B_{2m+2}(z,\rho).
\end{align*}

For $n=2m$, all variables can be grouped into reciprocal pairs.
Applying \eqref{eq:rows} to all $m$ pairs in $D_{2m}(Y_m)$ gives
a block diagonal matrix after the same reordering of the rows and
columns. Consequently,
\[
 D_{2m}(Y_m)=2^m C_m\V(W_m)^2\E_m(W_m)\Odd_m(W_m),
\]
where $C_m=\prod_{i=1}^m(y_i^{-1}-y_i)$. Since
$\V(Y_m)=C_m\V(W_m)^2$, it follows from \eqref{eq:Fdet} and
\eqref{eq:columns} that
\[
 F_{2m}(Y_m)=2\E_m(W_m)\Odd_m(W_m).
\]
Setting $y_1=\rho$ and $y_2=\cdots=y_m=1$, we obtain
\begin{align*}
 A_{2m}(z,\rho,\rho)
 &=2\rho^{2m+1}\E_m(0^{m-1},w(\rho))
                    \Odd_m(0^{m-1},w(\rho))\\
 &=2\rho^3 B_{2m}(z,\rho)B_{2m+1}(z,\rho).
\end{align*}
This completes the proof.
\end{proof}

Eliminating the factors $B_k$ from Theorem~\ref{th:main} and
Corollary~\ref{cor:double} gives, for $n\geq2$,
\begin{equation}\label{eq:product}
 (\rho+1)A_{n-1}(z,1)A_n(z,\rho,\rho)
 =2\rho A_n(z,\rho)A_{n-1}(z,\rho).
\end{equation}
Here the case $n=2$ follows directly from \eqref{eq:double}.
This is the specialization $x=1$, $y=z$, $z_1=\rho$ and
$z_2=\rho^{-1}$ of the ASM identity of Behrend, Di Francesco,
and Zinn-Justin~\cite[Theorem~2, Eq.~(27)]{BEZ13}. To see this,
one uses the above convention for the two boundary statistics
and the identity $A_k(z,\rho^{-1})=\rho^{-k-1}A_k(z,\rho)$
obtained by reversing the order of the columns.

\section{Some properties of the factors}\label{sec:conseq}

The following coefficient formulas allow us to compute both factors
directly from \eqref{eq:O} and \eqref{eq:E}.
For $H=E$ or $O$, write
\[
 c_{i,j}=[u^i]H_j(u),\qquad
 C_i=(c_{i,0},c_{i,1},\ldots,c_{i,m-1}).
\]
For $k\geq m-1$, let
\[
 D_{m,k}(H)=\det\begin{pmatrix}
 C_0\\[-2pt] \vdots\\ C_{m-2}\\ C_k
 \end{pmatrix},
\]
where for $m=1$ the determinant consists of the row $C_k$ only.

\begin{proposition}\label{prop:coeff}
For $m\geq1$, we have
\begin{align}
 B_{2m}(z,\rho)
 &=\sum_{j=0}^{m-1}D_{m,m-1+j}(E)\rho^{m-1-j}(\rho-1)^{2j},
 \label{eq:coeffE}\\
 B_{2m+1}(z,\rho)
 &=\sum_{j=0}^{m-1}D_{m,m-1+j}(O)\rho^{m-1-j}(\rho-1)^{2j}.
 \label{eq:coeffO}
\end{align}
\end{proposition}

\begin{proof}
Let $(H,\HH)$ be either $(E,\E)$ or $(O,\Odd)$. It suffices to
consider $m\geq2$. Set $w_m=w$ in the identity
\[
 \V(w_1,\ldots,w_m)\HH_m(w_1,\ldots,w_m)
 =\det\big[H_{j-1}(w_i)\big]_{1\leq i,j\leq m}.
\]
Taking the coefficient of $w_1^0w_2^1\cdots w_{m-1}^{m-2}$ on
both sides gives
\[
 w^{m-1}\HH_m(0^{m-1},w)
 =\det\begin{pmatrix}
 C_0\\[-2pt]\vdots\\ C_{m-2}\\
 \displaystyle\sum_{k=0}^{2m-2}C_k w^k
 \end{pmatrix}.
\]
Indeed, $\V(w_1,\ldots,w_{m-1})$ has total degree
$\binom{m-1}{2}$ and the coefficient of the indicated monomial
in this Vandermonde determinant is $1$. By linearity in the last
row, all terms with $k<m-1$ vanish. Hence
\[
 \HH_m(0^{m-1},w)=
 \sum_{j=0}^{m-1}D_{m,m-1+j}(H)w^j.
\]
Substituting $w=(\rho-1)^2/\rho$ and multiplying both sides by
$\rho^{m-1}$ proves the two identities.
\end{proof}

For instance, taking $m=3$ in \eqref{eq:coeffE}, we obtain
\begin{align*}
 B_6(z,\rho)
 &=2(z+6)(1+\rho^4)+(3z^2+20z+12)(\rho+\rho^3)\\
 &\quad{}+(z^3+6z^2+26z+12)\rho^2.
\end{align*}
The symmetry of the coefficients in this example holds in general.

\begin{corollary}\label{cor:pal}
The polynomials $B_{2m}(z,\rho)$ and $B_{2m+1}(z,\rho)$ are
palindromic in $\rho$ of degree $2m-2$. Moreover, for $m\geq2$,
\begin{equation}\label{eq:constant}
 B_{2m}(z,0)=2B_{2m-2}(z,1),\qquad
 B_{2m+1}(z,0)=B_{2m-1}(z,1).
\end{equation}
\end{corollary}

\begin{proof}
Each summand in \eqref{eq:coeffE} and \eqref{eq:coeffO} is
invariant under $P(\rho)\mapsto\rho^{2m-2}P(\rho^{-1})$.
To determine the constant terms, notice that deleting the first
row and first column of an ASM with a $1$ in its upper left corner
gives an arbitrary ASM of order one less, with the same number
of $-1$ entries. Thus $[\rho]A_n(z,\rho)=A_{n-1}(z,1)$ for $n\geq2$.
Taking the coefficient of $\rho$ in \eqref{eq:odd} with $m$
replaced by $m-1$ and in \eqref{eq:even}, respectively, gives
\begin{align*}
 B_{2m-1}(z,1)B_{2m}(z,0)
 &=2B_{2m-2}(z,1)B_{2m-1}(z,1),\\
 B_{2m}(z,1)B_{2m+1}(z,0)
 &=B_{2m-1}(z,1)B_{2m}(z,1).
\end{align*}
Since $A_n(z,1)$ is nonzero, so are all its factors. Cancelling
the common factors gives \eqref{eq:constant}. In particular, both
constant terms are nonzero. The case $m=1$ follows from
$B_2(z,\rho)=B_3(z,\rho)=1$.
\end{proof}

We conclude this paper with two specializations of the polynomials
$B_n(z,\rho)$.

\begin{proposition}\label{prop:values}
For $m\geq1$, we have
\begin{align}
 B_{2m}(0,\rho)&=\frac{(2m-2)!}{(m-1)!}
       \sum_{j=0}^{2m-2}\rho^j,\label{eq:zeroE}\\
 B_{2m+1}(0,\rho)&=(m-1)!\sum_{j=0}^{m-1}\rho^{2j},
       \label{eq:zeroO}\\
 B_{2m}(2,\rho)&=2^{(m-1)^2}(1+\rho)^{2m-2},\label{eq:twoE}\\
 B_{2m+1}(2,\rho)&=2^{(m-1)(m-2)}(1+\rho)^{2m-2}.\label{eq:twoO}
\end{align}
\end{proposition}

\begin{proof}
When $z=0$, the only ASMs contributing to $A_n(0,\rho)$ are
permutation matrices. Thus
\[
 A_n(0,\rho)=(n-1)!\rho(1+\rho+\cdots+\rho^{n-1}).
\]
By Lemma~\ref{lem:mt}, only triangles with no special entries
contribute to $B_{2m+1}(0,\rho)$. Starting with the bottom row
$(1,3,\ldots,2m-1)$, we obtain each successive row by deleting
one entry. For a fixed top entry $2j+1$, the other $m-1$ entries
can be deleted in any order. This proves \eqref{eq:zeroO}.
Since $B_{2m-1}(0,1)=(m-1)!$ for $m\geq2$, we obtain
\eqref{eq:zeroE} from \eqref{eq:odd}.

When $z=2$, we have $t=0$. In \eqref{eq:Fdet},
$u_i+v_i=x_i-x_i^{-1}$ and $u_iv_i=-1$. Thus
$h_j(u_i,v_i)$ is a monic polynomial of degree $j$ in
$x_i-x_i^{-1}$. Evaluating the Vandermonde determinant gives
\begin{align*}
 F_n(\xx)&=(x_1\cdots x_n)^{n-1}
 \prod_{1\leq i<j\leq n}
 \frac{(x_j-x_j^{-1})-(x_i-x_i^{-1})}{x_j-x_i}\\
 &=\prod_{1\leq i<j\leq n}(1+x_ix_j).
\end{align*}
Similarly, $a_ib_i=1$ and $a_i+b_i=(w_i+2)^2-2$ in
\eqref{eq:Gdet}. Hence
\[
 G_m(\xx)=(x_1\cdots x_m)^{m-1}
       \prod_{1\leq i<j\leq m}(w_i+w_j+4).
\]
Setting $x_1=\rho$ and all other variables equal to $1$, we obtain
\begin{align*}
 A_n(2,\rho)&=\rho\,2^{\binom{n-1}{2}}(1+\rho)^{n-1},\\
 B_{2m+1}(2,\rho)&=\rho^{m-1}4^{\binom{m-1}{2}}
       \big(w(\rho)+4\big)^{m-1}\\
 &=2^{(m-1)(m-2)}(1+\rho)^{2m-2}.
\end{align*}
Since $B_{2m-1}(2,1)=2^{(m-1)(m-2)}$ for $m\geq2$,
\eqref{eq:twoE} follows from \eqref{eq:odd}. The case $m=1$ is immediate.
\end{proof}

\section*{Declaration of AI assistance}

The author used ChatGPT (OpenAI) to assist in developing the proofs, preparing the manuscript, and polishing the language. The author take full responsibility for the content of the manuscript.

\section*{Acknowledgments}
The author was supported by the China Scholarship Council. The author would like to thank Guo-Niu Han for his valuable suggestions and many helpful discussions.

\end{document}